\documentclass[12pt]{amsart}

\usepackage{amssymb}
\usepackage{graphicx}
\usepackage{caption}
\usepackage{microtype}
\allowdisplaybreaks

\theoremstyle{plain}
\newtheorem{theorem}{Theorem}[section]
\newtheorem{definition}[theorem]{Definition}
\newtheorem{lemma}[theorem]{Lemma}

\newtheorem{remark}[theorem]{Remark}
\newtheorem{proposition}[theorem]{Proposition}

\numberwithin{equation}{section}

\begin{document}

\title{Complete classification of linear Weingarten ruled surfaces in isotropic three-space}

\author{Jin Ju Seo}
\address{Department of Mathematics, Korea University, Seoul 02841, Republic of Korea}
\email{westpearl82@gmail.com}


\begin{abstract}
This paper presents a complete classification of ruled surfaces satisfying the general linear Weingarten condition $aK+bH=c$ in the isotropic three-space $\mathbb{I}^3$. Using a Hermitian matrix model, we reduce every curvature condition to a single master polynomial identity and introduce a degree analysis method based on an orthogonal parametrization of the ruling. Through this framework we classify minimal, constant mean curvature, developable, and constant Gaussian curvature ruled surfaces. In particular, a non-zero constant mean curvature or a non-zero constant Gaussian curvature forces the projections of the rulings onto the $xy$-plane to be parallel, and no ruled surface has positive constant Gaussian curvature. We prove that, for $a,b\neq0$, whenever the ruling direction is non-constant ($\theta'\neq0$), the surface degenerates to a non-isotropic plane, so every non-planar linear Weingarten ruled surface has $\theta'=0$. We further show that every such non-planar solution, for any $c\in\mathbb{R}$ including the case $c=0$, is a linear combination of an isotropic hyperbolic paraboloid and an isotropic parabolic cylinder, with the Weingarten coefficients $(a,b,c)$ determining the combination weights.
\end{abstract}

\maketitle

\markboth{J. J. Seo}{Linear Weingarten ruled surfaces in isotropic three-space}

\section{Introduction}
\label{Sec:1}

The classification of surfaces in geometric spaces is a fundamental topic in classical differential geometry. In particular, a surface on which a specific functional relationship $U(K, H) = 0$ holds between the Gaussian curvature $K$ and the mean curvature $H$ is called a Weingarten surface. Among them, general linear Weingarten surfaces, which satisfy the linear relation $aK + bH = c$ for real constants $a, b,$ and $c$, have been extensively studied in various ambient spaces such as Euclidean and Lorentz-Minkowski spaces.

Ruled surfaces, generated by a one-parameter family of straight lines, are important subjects in surface theory due to their intuitive parametrizations and rich geometric properties. In the three-dimensional Euclidean space $\mathbb{E}^3$, Catalan's theorem states that the only minimal ruled surfaces ($H=0$) are the plane and the helicoid. Furthermore, developable surfaces ($K=0$) in $\mathbb{E}^3$ are completely classified into planes, cylinders, cones, and tangent surfaces. Beyond these classical results, Dillen and K\"{u}hnel \cite{DillenKuhnel} initiated the classification of \emph{ruled Weingarten surfaces} satisfying a general functional relation $U(K,H)=0$ in the Lorentz-Minkowski 3-space, showing that, apart from developable surfaces and surfaces ruled by null directions, such surfaces are generated by Lorentzian screw motions of straight lines. This result has since motivated numerous extensions of the ruled Weingarten classification problem to other ambient spaces. Kim and Yoon \cite{KimYoon} studied ruled surfaces in the Minkowski 3-space satisfying $aH+bK=\text{constant}$.

Extending this classical surface theory from non-degenerate spaces to degenerate spaces is a natural geometric problem. As introduced by Seo and Yang \cite{Seo_ZMC}, if we consider a one-parameter family of metrics $ds_\epsilon^2 = dx_1^2 + dx_2^2 + \epsilon dx_3^2$ on the standard coordinate system $(x_1, x_2, x_3)$ of $\mathbb{R}^3$, the limit as $\epsilon \to 0$ naturally yields the isotropic three-space $\mathbb{I}^3$ equipped with coordinates $(x, y, l)$. Due to this specific degeneracy based on Cayley-Klein geometry, surfaces in $\mathbb{I}^3$ exhibit geometric and algebraic structures distinct from those in non-degenerate spaces. Recently, pioneering studies on special surfaces (e.g., minimal, CMC, and Weingarten surfaces) in isotropic spaces have been conducted by Aydin \cite{Aydin, AydinOgrenmis} and \"{O}\u{g}renmi\c{s} \cite{OgrenmisRot}. However, many previous approaches rely on algebraically solving individual nonlinear partial differential equations, which limits the development of a unified geometric principle encompassing various curvature conditions.

In particular, Aydin and \"{O}\u{g}renmi\c{s} \cite{AydinOgrenmis} obtained a complete classification of the linear Weingarten relation $aK+bH=c$ in $\mathbb{I}^3$, but restricted to factorable surfaces of the form $z=f(x)g(y)$; further studies have classified linear Weingarten surfaces within other special subclasses, such as rotational \cite{OgrenmisRot} and helicoidal \cite{YoonLeeHeli} surfaces. All of these approaches solve the governing nonlinear partial differential equation for a graph-type surface directly, on a case-by-case algebraic basis for each curvature condition. While effective for their respective surface classes, none of these approaches specialize to, nor provide a unified treatment for, the ruled surface class with a general (unrestricted) ruling direction $\theta(u)$, nor do they reveal a structural algebraic relationship among the resulting curvature conditions across different values of the Weingarten coefficients $(a,b,c)$.

The classification of ruled surfaces in isotropic space is closely related to analogous problems in other ambient geometries, such as the Heisenberg group \cite{ShinKimKohLeeYangHeisenberg}, the Berger sphere \cite{ShinKimKohLeeYang}, and Minkowski 3-space. Notably, the classification obtained in \cite{ShinKimKohLeeYangHeisenberg} -- that ruled minimal surfaces in the Heisenberg group reduce to planes, helicoids, and hyperbolic paraboloids -- exhibits a structural parallel with Theorem \ref{thm:minimal} of the present paper, where minimal ruled surfaces in $\mathbb{I}^3$ are likewise shown to be non-isotropic planes, isotropic hyperbolic paraboloids, or generalized isotropic helicoids, according to the vanishing or non-vanishing of the ruling's angular velocity $\theta'(u)$. The degree analysis method introduced in this paper is not restricted to the isotropic setting in principle.

To the best of our knowledge, a complete classification of the general linear Weingarten condition $aK+bH=c$ for the ruled surface class -- with an unrestricted ruling direction $\theta(u)$ -- has not previously been obtained in the isotropic setting, where prior studies have been confined to special subclasses such as factorable \cite{AydinOgrenmis}, rotational \cite{OgrenmisRot}, and helicoidal \cite{YoonLeeHeli} surfaces. A related but distinct curvature condition, the constant ratio of principal curvatures $\kappa_1/\kappa_2=$const (equivalently $H^2/K=$const), was recently classified for the ruled surface class in isotropic geometry by Yorov, Skopenkov, and Pottmann \cite{YorovSkopenkovPottmann}; since this condition is generally independent of the linear relation $aK+bH=c$ considered here, neither their classification nor the one obtained in this paper subsumes the other, although the helicoid and certain hyperbolic paraboloids appear in both. Rather than solving the curvature PDE surface-by-surface, as in \cite{AydinOgrenmis, OgrenmisRot, YoonLeeHeli}, or relying on the case-by-case differential-equation techniques used for the Minkowski setting \cite{DillenKuhnel}, we reduce every curvature condition to a single algebraic identity, the master polynomial identity \eqref{eq:master_poly}, and classify surfaces via a degree analysis of this identity with respect to the ruling parameter $v$. This approach reproduces and completes the known classification of minimal, developable, and constant-curvature ruled surfaces in $\mathbb{I}^3$, and, as shown in Theorem \ref{thm:weingarten_general}, it also covers a non-planar surface family satisfying the homogeneous condition $aK+bH=0$ with $\theta'(u)=0$ and $C_1 \neq 0$.

This paper aims to provide a geometric classification of ruled surfaces in isotropic space, overcoming previous algebraic limitations. The current study is based on the following three geometric observations:

\begin{enumerate}
    \item Linear combination of basic quadric surfaces: In Euclidean space $\mathbb{E}^3$, ruled surfaces with non-zero constant Gaussian or mean curvatures are highly restricted. However, in the isotropic space $\mathbb{I}^3$, where distances along the isotropic direction ($l$-axis) are degenerate, classical quadric surfaces such as hyperbolic paraboloids ($K<0$) and parabolic cylinders ($H=c$) naturally exist as ruled surfaces with constant curvatures. This paper demonstrates that the coefficients $(a, b, c)$ of the linear Weingarten condition $aK+bH=c$ serve as precise parameters determining the linear combination of these basic quadric surfaces, for every value of $c \in \mathbb{R}$.
    \item Unified classification via the angular velocity of the ruling ($\theta'(u)$): To analyze the differential geometric quantities, we introduce the direction angle $\theta(u)$ of the ruling under an orthogonal parametrization. We prove that the classifications of minimal, developable, and Weingarten ruled surfaces are ultimately determined by a single geometric criterion: whether the ruling twists ($\theta' \neq 0$) or translates in a parallel manner ($\theta'=0$).
    \item Geometric parallels with Euclidean space: Despite the different metric structures of $\mathbb{I}^3$ and $\mathbb{E}^3$, a geometric property is shared between them: to obtain a non-planar surface of non-zero constant curvature, the angular velocity of the ruling must vanish ($\theta'=0$). We provide a comparative analysis of this property.
\end{enumerate}

This paper is organized as follows. Section \ref{Sec:2} reviews the Hermitian matrix model of isotropic space and derives the master polynomial identity, which forms the mathematical foundation of the subsequent sections. Sections \ref{Sec:3} and \ref{Sec:4} focus on the mean curvature and Gaussian curvature conditions, respectively, classifying minimal, CMC, developable, and CGC ruled surfaces. Finally, Section \ref{Sec:5} integrates these methods to prove that every non-planar general linear Weingarten ruled surface, for any $c \in \mathbb{R}$, uniquely exists as a linear combination of an isotropic hyperbolic paraboloid and an isotropic parabolic cylinder, completing the classification.

\section{Preliminaries and Geometric Setup}
\label{Sec:2}

In this section, we define the Hermitian matrix model of the isotropic three-space $\mathbb{I}^3$ and compute the fundamental forms of ruled surfaces, which are necessary to derive our main results. Based on these computations, we derive the master curvature equation in the form of an algebraic polynomial identity, which serves as the foundation for all classification theorems in this paper.

\begin{definition}[Hermitian matrix model of isotropic space]
Unlike the three-dimensional Euclidean space $\mathbb{E}^3$, which treats all directions equally, the isotropic three-space $\mathbb{I}^3$ is equipped with a degenerate metric $ds^2 = dx^2 + dy^2$ that measures only the planar distance in the standard coordinate system $(x, y, l)$ \cite{Sachs, Strubecker}. To compute geometric quantities algebraically, we identify a point $(x, y, l)$ with an element of the set of $2 \times 2$ Hermitian matrices $\mathcal{H}erm(2, \mathbb{C})$ as follows:
\begin{equation}
X = \begin{pmatrix} 2l & x+iy \\ x-iy & 0 \end{pmatrix}.
\end{equation}
In this model, the inner product of two matrices $A$ and $B$ is defined as follows, and the squared norm of a vector $X$ is simply given by $\langle X, X \rangle = -\det X$:
\begin{equation}
\langle A, B \rangle = -\frac{1}{2} \left( \det(A+B) - \det A - \det B \right).
\end{equation}
\end{definition}

\begin{definition}[Non-isotropic ruled surface and the first fundamental form]
A ruled surface $M$ in $\mathbb{I}^3$ is parametrized by $X(u,v) = \alpha(u) + v\beta(u)$, where $\alpha(u) = (\alpha_1, \alpha_2, \alpha_3)$ is the base curve and $\beta(u) = (\beta_1, \beta_2, \beta_3)$ is the ruling vector field. Assuming the rulings are non-isotropic, we normalize them such that $\langle \beta, \beta \rangle = \beta_1^2 + \beta_2^2 = 1$, which allows us to set $\beta_1 = \cos\theta(u)$ and $\beta_2 = \sin\theta(u)$. Defining $W = \alpha_1'\sin\theta - \alpha_2'\cos\theta$ as the component of the $xy$-velocity of the base curve normal to the ruling, it can be verified that the square of the area element of the first fundamental form is always given as a perfect square with respect to the parameter $v$, even without the orthogonal condition $F=0$:
\begin{equation}
EG - F^{2} = (\theta' v - W)^{2}.
\end{equation}
Here, $\theta'$ represents the angular velocity of the ruling projected onto the $xy$-plane. The vanishing of this term is a geometric indicator that determines the classification of surfaces in this study. Throughout this paper, when we say that the direction of the ruling is constant or that the ruling translates in parallel ($\theta'=0$), we mean that the projections of the rulings onto the $xy$-plane are parallel; the rulings themselves need not be parallel in $\mathbb{R}^3$.
\end{definition}

\begin{lemma}[Gauss map and coefficients of the second fundamental form]
The lightlike Gauss map matrix $\mathcal{G}$ of the ruled surface $M$ is uniquely determined by the conditions $\langle \mathcal{G}, \mathcal{G} \rangle = 0$, $\langle \mathcal{G}, p \rangle = -1$, and $\langle \mathcal{G}, X_u \rangle = \langle \mathcal{G}, X_v \rangle = 0$ (where $p = \begin{pmatrix} 2 & 0 \\ 0 & 0 \end{pmatrix}$ is an auxiliary Hermitian matrix introduced to normalize the Gauss map). Using this, the coefficients of the second fundamental form are computed as $n = \langle X_v, \mathcal{G}_v \rangle = 0$, and the remaining coefficients $l = \langle X_u, \mathcal{G}_u \rangle$ and $m = \langle X_u, \mathcal{G}_v \rangle$ are concisely expressed using the determinants of three-dimensional vectors as follows:
\begin{equation}
m = \frac{\det(\alpha', \beta, \beta')}{W - \theta'v}, \quad l = \frac{\det(\alpha'+v\beta', \beta, \alpha''+v\beta'')}{W - \theta'v}.
\end{equation}
\end{lemma}
\begin{proof}
The above results are straightforwardly derived through direct algebraic computations involving systems of equations and the inner product properties of the matrix model; thus, the proof is omitted in this paper.
\end{proof}

Following \cite[Definition~12]{Seo_ZMC}, the Gaussian curvature $K$ and the mean curvature $H$ of $M$ are defined by
\begin{equation}
K = \frac{ln-m^2}{EG-F^2}, \qquad H = \frac{En-2Fm+Gl}{2(EG-F^2)}, \label{eq:KH_def}
\end{equation}
where $E=\langle X_u,X_u\rangle$, $F=\langle X_u,X_v\rangle$, and $G=\langle X_v,X_v\rangle=1$.

\begin{proposition}[Master polynomial identity for linear Weingarten surfaces]
A ruled surface in $\mathbb{I}^3$ satisfies the general linear Weingarten condition $aK + bH = c$ if and only if the following algebraic polynomial identity with respect to the parameter $v$ holds:
\begin{equation}
2a(-m^{2}) + b(l - 2Fm) = 2c(EG - F^{2}). \label{eq:master_poly}
\end{equation}
\end{proposition}
Equation \eqref{eq:master_poly} allows us to analyze the geometric curvature conditions according to the coefficients $(a, b, c)$. We subdivide and prove the subsequent sections based on the coefficient conditions of equation \eqref{eq:master_poly} as follows:
\begin{itemize}
    \item Minimal surfaces (Section \ref{subsec:minimal}): $a=0, b=1, c=0 \implies l - 2Fm = 0$
    \item Constant mean curvature (CMC) surfaces (Section \ref{subsec:cmc}): $a=0, b=1, c \neq 0 \implies l - 2Fm = 2c(EG - F^2)$
    \item Developable surfaces (Section \ref{subsec:dev}): $a=1, b=0, c=0 \implies -2m^2 = 0$
    \item Constant Gaussian curvature (CGC) surfaces (Section \ref{subsec:cgc}): $a=1, b=0, c \neq 0 \implies -2m^2 = 2c(EG - F^2)$
    \item General linear Weingarten surfaces (Section \ref{Sec:5}): $a \neq 0, b \neq 0, c \in \mathbb{R}$.
\end{itemize}
Consequently, all geometric curvature conditions are reduced to algebraic degree analysis problems of polynomials with respect to the parameter $v$, which simplifies the classification problems in the subsequent sections.

\section{Classification by Mean Curvature}
\label{Sec:3}

In this section, based on the master polynomial identity established in Section \ref{Sec:2}, we completely classify the ruled surfaces in $\mathbb{I}^3$ according to the conditions on the coefficients $(a, b, c)$.

\subsection{Minimal Ruled Surfaces ($H=0$)}
\label{subsec:minimal}

First, we consider the case of minimal ruled surfaces, where the mean curvature is zero. By substituting $a=0, b=1, c=0$ into the master equation \eqref{eq:master_poly}, the condition simplifies as follows:
\begin{equation}
l - 2Fm = 0.
\end{equation}
Expanding the coefficients $l$ and $m$ of the second fundamental form into their explicit determinant forms and substituting them into the above equation, we obtain the following quadratic identity by rearranging the terms in descending powers of the parameter $v$:
\begin{multline}
-\det(\beta, \beta', \beta'') v^2 + \left[ \det(\alpha', \beta, \beta'') - \det(\alpha'', \beta, \beta') \right] v \\
+ \left[ \det(\alpha', \beta, \alpha'') - 2F\det(\alpha', \beta, \beta') \right] = 0. \label{eq:min_poly}
\end{multline}
Since this identity must hold for all $v \in \mathbb{R}$, the coefficient of each power of $v$ must be zero. Applying the orthogonal parametrization condition $F=0$, the second part of the constant term vanishes, which simplifies the system of differential equations.

In particular, substituting $\beta(u) = (\cos\theta(u), \sin\theta(u), \beta_3(u))$ into the condition for the coefficient of the highest degree term ($v^2$) yields the relation $\beta_3(\theta')^3 - \beta_3'\theta'' + \beta_3''\theta' = 0$. This indicates that the classification of the surface depends on the angular velocity $\theta'(u)$ of the ruling. Based on this, we derive the following classification theorem.

\begin{theorem} \label{thm:minimal}
Let $M$ be a non-isotropic ruled surface in $\mathbb{I}^3$ parametrized by $X(u,v) = \alpha(u) + v\beta(u)$ (with $\langle \beta, \beta \rangle = 1$ and $F=0$). Then $M$ is a minimal ruled surface ($H=0$) if and only if it is classified into one of the following two cases depending on the value of $\theta'(u)$:
\begin{enumerate}
    \item Case $\theta'(u) = 0$ (Constant direction ruling): $M$ is either a non-isotropic plane or an isotropic hyperbolic paraboloid in three-dimensional space.
    \item Case $\theta'(u) \neq 0$ (Rotating ruling): $M$ is a generalized isotropic helicoid where the base curve and the ruling simultaneously satisfy the following system of three differential equations:
    \begin{align}
        &\det(\beta, \beta', \beta'') = 0, \label{eq:thm_min1} \\
        &\det(\alpha', \beta, \beta'') - \det(\alpha'', \beta, \beta') = 0, \label{eq:thm_min2} \\
        &\det(\alpha', \beta, \alpha'') = 0. \label{eq:thm_min3}
    \end{align}
\end{enumerate}
\end{theorem}

\begin{figure}[htbp]
    \centering
    \begin{minipage}[b]{0.47\linewidth}
        \centering
        \includegraphics[height=3.8cm]{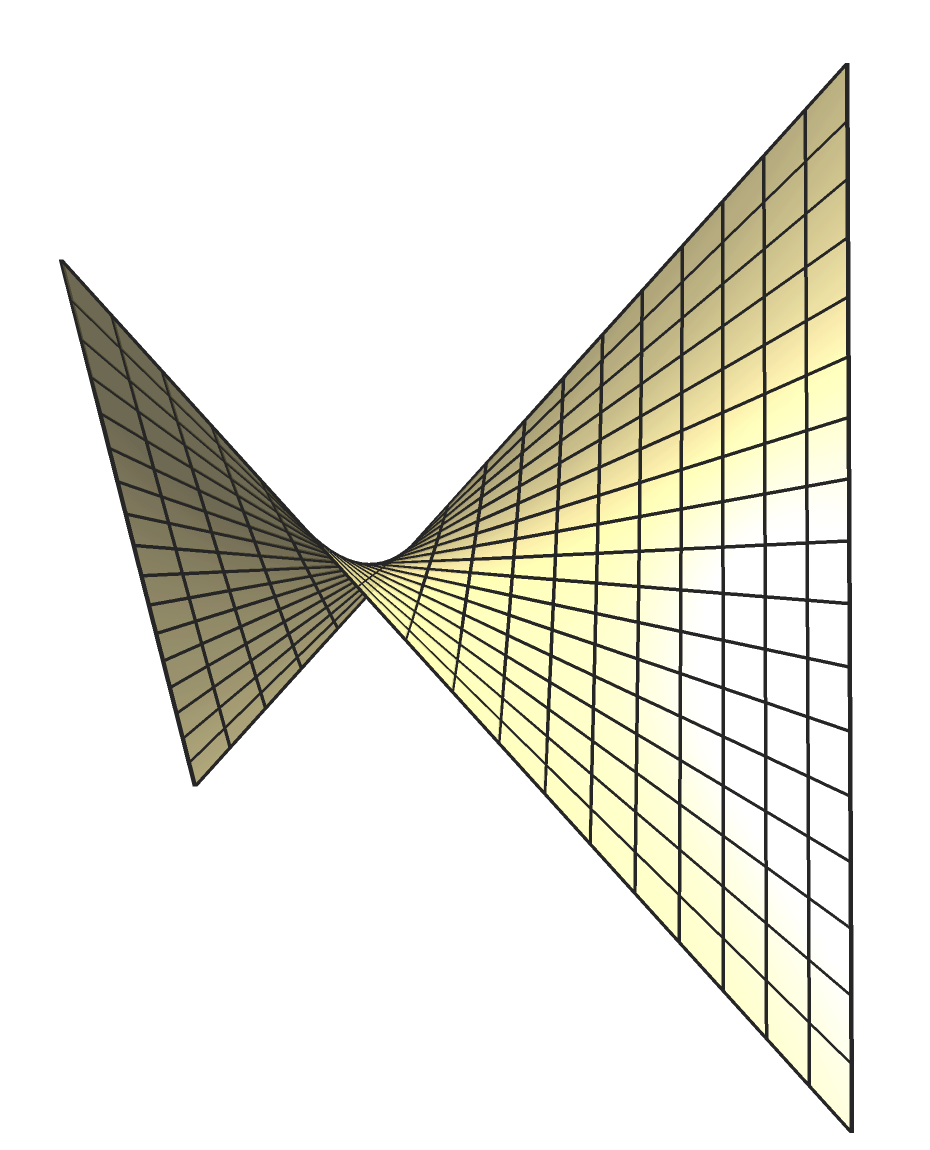}
        \par\vspace{0.2cm}
        (a) Isotropic hyperbolic paraboloid \\ ($\theta'=0$)
    \end{minipage}
    \hfill
    \begin{minipage}[b]{0.47\linewidth}
        \centering
        \includegraphics[height=3.8cm]{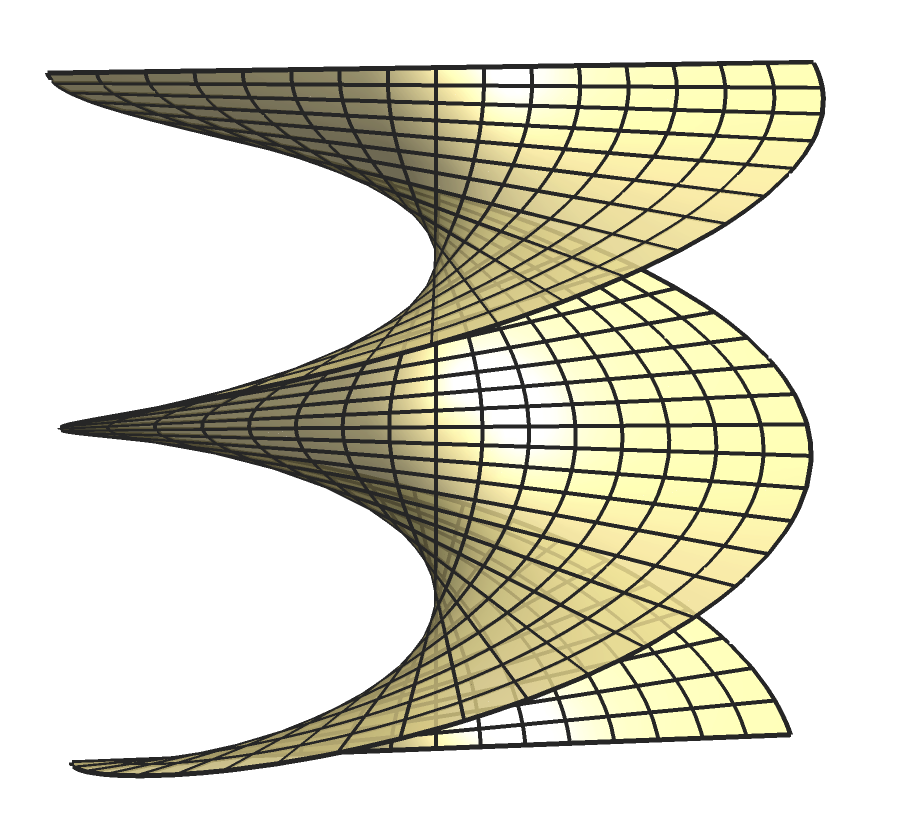}
        \par\vspace{0.2cm}
        (b) Generalized isotropic helicoid \\ ($\theta' \neq 0$)
    \end{minipage}
    \caption{Minimal ruled surfaces ($H=0$) in isotropic three-space.}
    \label{fig:minimal_surfaces}
\end{figure}

\begin{proof}
We first prove the case where $\theta'(u) = 0$. If $\theta' = 0$, equation \eqref{eq:thm_min1} holds trivially. Substituting this condition into equations \eqref{eq:thm_min2} and \eqref{eq:thm_min3}, the system reduces to the following two equations involving $W$:
\begin{equation}
W\beta_3'' - \beta_3'W' = 0, \quad \text{and} \quad \alpha_3''W - \alpha_3'W' = 0.
\end{equation}
Dividing both sides by $W^2$ yields exactly the form of the quotient rule, i.e., $\frac{d}{du}\left(\frac{\beta_3'}{W}\right) = 0$ and $\frac{d}{du}\left(\frac{\alpha_3'}{W}\right) = 0$. Integrating these gives the following for integration constants $C_1, C_2$:
\begin{equation}
\beta_3' = C_1 W, \quad \alpha_3' = C_2 W.
\end{equation}
Since $\theta'(u)=0$, the direction of the ruling is constant. Without loss of generality, up to an isotropic rigid motion, we may set $\theta = \frac{\pi}{2}$. Then, since $F = \alpha_2' = 0$, we can choose $\alpha_2(u) = 0$, which implies $W = \alpha_1'$. Therefore, integrating $\beta_3' = C_1 \alpha_1'$ and $\alpha_3' = C_2 \alpha_1'$ yields the following (where $D_1, D_2$ are integration constants):
\begin{equation}
\beta_3(u) = C_1 \alpha_1(u) + D_1, \quad \alpha_3(u) = C_2 \alpha_1(u) + D_2.
\end{equation}
Substituting these into the surface parametrization
\begin{equation*}
X(u,v) = (\alpha_1(u),\ v,\ \alpha_3(u) + v\beta_3(u))
\end{equation*}
and applying the coordinate transformation $x = \alpha_1(u)$, $y = v$, we obtain the isotropic height function $l(x,y)$ of the surface as the following polynomial:
\begin{equation}
l(x,y) = C_1 xy + C_2 x + D_1 y + D_2. \label{eq:surface_eq}
\end{equation}
If $C_1 = 0$, equation \eqref{eq:surface_eq} becomes $l = C_2 x + D_1 y + D_2$, which is the equation of a plane. On the other hand, if $C_1 \neq 0$, it can be transformed into the form $L = C_1 XY$ via a suitable coordinate translation ($X = x + \frac{D_1}{C_1}, Y = y + \frac{C_2}{C_1}$), which represents exactly an isotropic hyperbolic paraboloid (see Figure \ref{fig:minimal_surfaces}(a)). The second case, where $\theta'(u) \neq 0$, is directly derived from the condition that the coefficient of each degree in the identity \eqref{eq:min_poly} must be zero, forming a generalized isotropic helicoid (see Figure \ref{fig:minimal_surfaces}(b)).
\end{proof}

\begin{remark}
The results of this theorem are geometrically analogous to the classical Catalan's theorem in Euclidean space $\mathbb{E}^3$. In $\mathbb{E}^3$, minimal ruled surfaces exist only as planes ($\theta'=0$) and helicoids ($\theta' \neq 0$). Under the specific metric structure of the isotropic space $\mathbb{I}^3$, these two geometric frameworks—where the ruling translates parallelly or twists—manifest as the isotropic hyperbolic paraboloid and the generalized isotropic helicoid, respectively.
\end{remark}

\subsection{Constant Mean Curvature Ruled Surfaces ($H=c \neq 0$)}
\label{subsec:cmc}

In this subsection, we classify ruled surfaces with a non-zero constant mean curvature $H = c$ ($c \neq 0$). Substituting $a=0, b=1$ into the master equation \eqref{eq:master_poly}, the condition is given as follows:
\begin{equation}
l - 2Fm = 2c(EG - F^2). \label{eq:cmc_main}
\end{equation}

As derived in Section \ref{Sec:2}, the denominator of the components of the Gauss map $\mathcal{G}$ in the matrix operations to compute the coefficients $l$ and $m$ of the second fundamental form is given by $\beta_1 x_2 - \beta_2 x_1 = \theta' v - W$, where $x_1, x_2$ are the first two components of $X_u$. Thus, $l - 2Fm$ takes the form of a rational function where the denominator is $W - \theta' v$ and the numerator is a polynomial $Q(v)$ of degree at most 2 in $v$.
Since the determinant of the first fundamental form is also $EG - F^2 = (\theta' v - W)^2$, multiplying both sides of equation \eqref{eq:cmc_main} by $W - \theta' v$ yields the following polynomial identity:
\begin{equation}
Q(v) = 2c(W - \theta' v)^3. \label{eq:cmc_poly}
\end{equation}

Expanding the right-hand side of equation \eqref{eq:cmc_poly} with respect to the parameter $v$ gives the following:
\begin{equation}
\text{R.H.S.} = 2c \left[ W^3 - 3\theta' W^2 v + 3(\theta')^2 W v^2 - (\theta')^3 v^3 \right].
\end{equation}
While the left-hand side $Q(v)$ is structurally a polynomial of degree at most 2, the right-hand side is strictly a polynomial of degree 3 if $\theta' \neq 0$. For this identity to hold for all $v \in \mathbb{R}$, the coefficient of $v^3$ on the right-hand side must be zero. That is, $2c(\theta')^3 = 0$.
Since we assume $c \neq 0$, the angular velocity of the ruling must necessarily be $\theta'(u) = 0$. This proves that ruled surfaces with $H=c \neq 0$ in $\mathbb{I}^3$ can only exist with rulings whose projections onto the $xy$-plane are parallel.

Based on this, we solve the equations for the case $\theta'(u) = 0$ to specify the explicit form of the surface.
When $\theta' = 0$, the right-hand side of equation \eqref{eq:cmc_poly} becomes $2cW^3$, a constant independent of $v$, and the left-hand side $Q(v)$ accordingly degenerates to a polynomial of degree 1. Therefore, the equation simplifies to the following:
\begin{equation}
(\beta_3''W - \beta_3'W')v + (\alpha_3''W - \alpha_3'W') = 2cW^3.
\end{equation}
Comparing the coefficients, we obtain the following two differential equations:
\begin{equation}
\beta_3''W - \beta_3'W' = 0, \quad \text{and} \quad \alpha_3''W - \alpha_3'W' = 2cW^3. \label{eq:cmc_diff}
\end{equation}

Since $\theta' = 0$, we may set $\theta = \frac{\pi}{2}$ for convenience. By the condition $F=0$, $\alpha_2(u)=0$ and $W = \alpha_1'$. The first differential equation is integrated to $\beta_3(u) = C_1 \alpha_1(u) + C_2$ using the quotient rule, identically to the minimal surface case.
Substituting $W = \alpha_1'$ into the second differential equation and dividing both sides by $(\alpha_1')^2$ yields the following:
\begin{equation}
\frac{\alpha_3'' \alpha_1' - \alpha_3' \alpha_1''}{(\alpha_1')^2} = 2c \alpha_1' \implies \frac{d}{du}\left( \frac{\alpha_3'}{\alpha_1'} \right) = 2c \alpha_1'.
\end{equation}
Integrating this with respect to $u$ gives $\frac{\alpha_3'}{\alpha_1'} = 2c \alpha_1 + d_1$. Multiplying both sides by $\alpha_1'$ and integrating again yields the isotropic coordinate component of the base curve (where $d_1, d_2$ are integration constants):
\begin{equation}
\alpha_3(u) = c (\alpha_1(u))^2 + d_1 \alpha_1(u) + d_2.
\end{equation}
Substituting these into the surface equation $l = \alpha_3(u) + v\beta_3(u)$ and replacing the coordinates with $x = \alpha_1(u), y = v$, the surface is given in the form of a quadratic polynomial:
\begin{equation}
l(x,y) = c x^2 + C_1 xy + d_1 x + C_2 y + d_2. \label{eq:cmc_surface}
\end{equation}

At this point, let us consider the properties of isotropic rigid motions in $\mathbb{I}^3$. Within the group of transformations preserving the isotropic metric $ds^2 = dx^2 + dy^2$, adding or subtracting linear terms along the isotropic direction ($l$-axis) (e.g., $Z = l - d_1 x - C_2 y - d_2$) is an admissible coordinate transformation that does not change the geometric invariants. If $C_1 = 0$, this transformation simplifies equation \eqref{eq:cmc_surface} to the standard form of a parabolic cylinder, $l = cx^2$. If $C_1 \neq 0$, the same transformation gives $l = C_1 xy + cx^2$, which is a linear combination of an isotropic hyperbolic paraboloid and an isotropic parabolic cylinder; this agrees with the formula of Theorem \ref{thm:weingarten_general} for $a=0$, $b=1$. Combining this analysis, we derive the following theorem.

\begin{figure}[htbp]
    \centering
    \includegraphics[height=4.5cm]{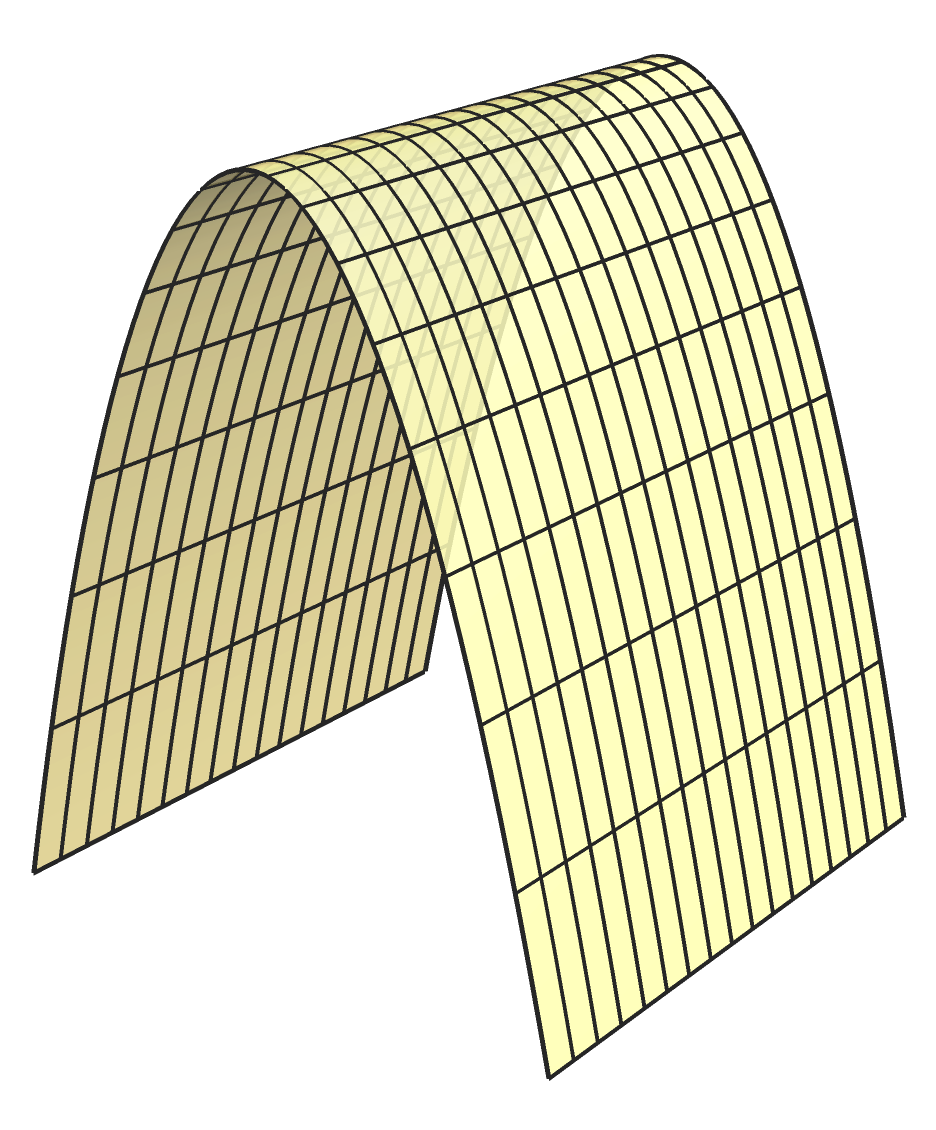}
    \caption{Isotropic parabolic cylinder ($H=c \neq 0$, $\theta'=0$).}
    \label{fig:cmc_surface}
\end{figure}

\begin{theorem} \label{thm:cmc}
Let $M$ be a non-isotropic ruled surface in $\mathbb{I}^3$. $M$ has a non-zero constant mean curvature $H = c$ if and only if it is determined according to the rotation of the ruling as follows:
\begin{enumerate}
    \item Case $\theta'(u) \neq 0$: An inconsistency ($2c(\theta')^3 = 0$) arises when comparing the coefficients of the $v^3$ degree term in the equation. Therefore, ruled surfaces with $H=c$ and a rotating ruling do not exist in $\mathbb{I}^3$.
    \item Case $\theta'(u) = 0$: The ruling remains parallel, and the surface is congruent to $l = C_1 xy + cx^2$, which is an isotropic parabolic cylinder ($l = cx^2$) when $C_1 = 0$, satisfying the differential equation $W\alpha_3'' - \alpha_3'W' = 2cW^3$ (see Figure \ref{fig:cmc_surface}).
\end{enumerate}
\end{theorem}

\begin{remark}
Theorem \ref{thm:cmc} confirms that in order to attain a non-zero constant mean curvature ($H=c \neq 0$), the angular velocity of the ruling must vanish ($\theta'=0$). This shares a geometric intuition with the classical theorem in Euclidean space $\mathbb{E}^3$, which states that the only ruled surface with a non-zero constant mean curvature is the circular cylinder (whose rulings have a constant direction). That is, despite the differences in the metric structures of the spaces, the geometric principle holds that the twisting of the ruling must be suppressed to maintain a non-zero constant curvature.
\end{remark}

\section{Classification by Gaussian Curvature}
\label{Sec:4}

In this section, we classify ruled surfaces in $\mathbb{I}^3$ based on conditions regarding the Gaussian curvature $K$. From the Gaussian curvature formula derived in Section \ref{Sec:2}, we have $K = \frac{-m^2}{EG-F^2}$. Through explicit component calculations, it can be observed that the numerator of $m$ is $\det(\alpha', \beta, \beta') = \alpha_3'\theta' + \beta_3'W$, which is independent of $v$, so that $m = \frac{\alpha_3'\theta' + \beta_3'W}{W - \theta'v}$. Thus, the curvature equation is rewritten as follows:
\begin{equation}
K = -\frac{(\alpha_3'\theta' + \beta_3'W)^{2}}{(\theta'v - W)^{4}}.
\end{equation}

\subsection{Developable Surfaces ($K=0$)}
\label{subsec:dev}

We classify ruled surfaces with zero Gaussian curvature, i.e., developable surfaces. A necessary and sufficient condition for $K = 0$ is that the numerator part vanishes, $\det(\alpha', \beta, \beta') = 0$. Applying the orthogonal condition $F=0$ and the definition of the area element $W$, this condition reduces to the following single differential equation:
\begin{equation}
\alpha_3'\theta' + \beta_3'W = 0. \label{eq:dev_main}
\end{equation}
To analyze the solutions of this equation, we divide it into two cases based on the angular velocity $\theta'(u)$ of the ruling.

\begin{theorem} \label{thm:developable}
A non-isotropic ruled surface $M$ in $\mathbb{I}^3$ is a developable surface ($K=0$) if and only if it is congruent to one of the following:
\begin{enumerate}
    \item Case $\theta'(u) = 0$: A cylindrical surface in three-dimensional space.
    \item Case $\theta'(u) \neq 0$: A cone or the tangent surface of a base curve.
\end{enumerate}
\end{theorem}

\begin{figure}[htbp]
    \centering
    \begin{minipage}[b]{0.31\linewidth}
        \centering
        \includegraphics[height=4cm]{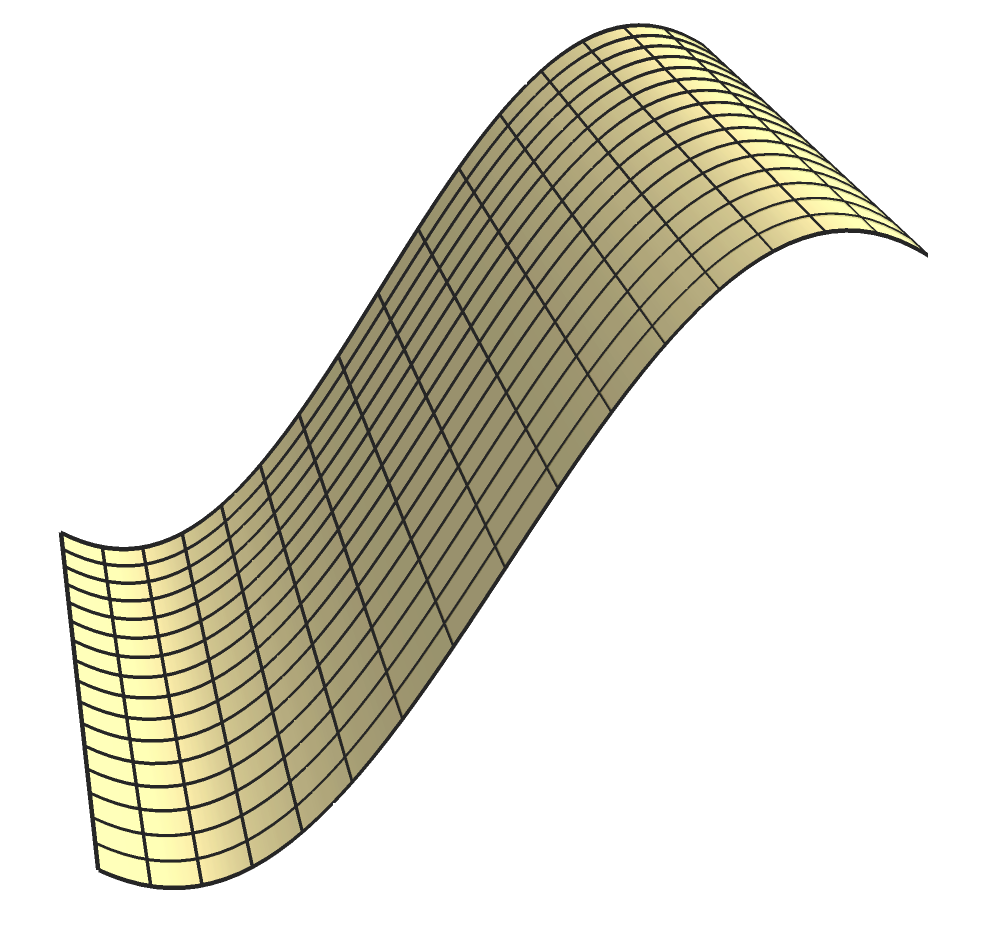}
        \par\vspace{0.2cm}
        (a) Cylindrical surface \\ ($\theta'=0$)
    \end{minipage}%
    \hfill
    \begin{minipage}[b]{0.31\linewidth}
        \centering
        \includegraphics[height=4cm]{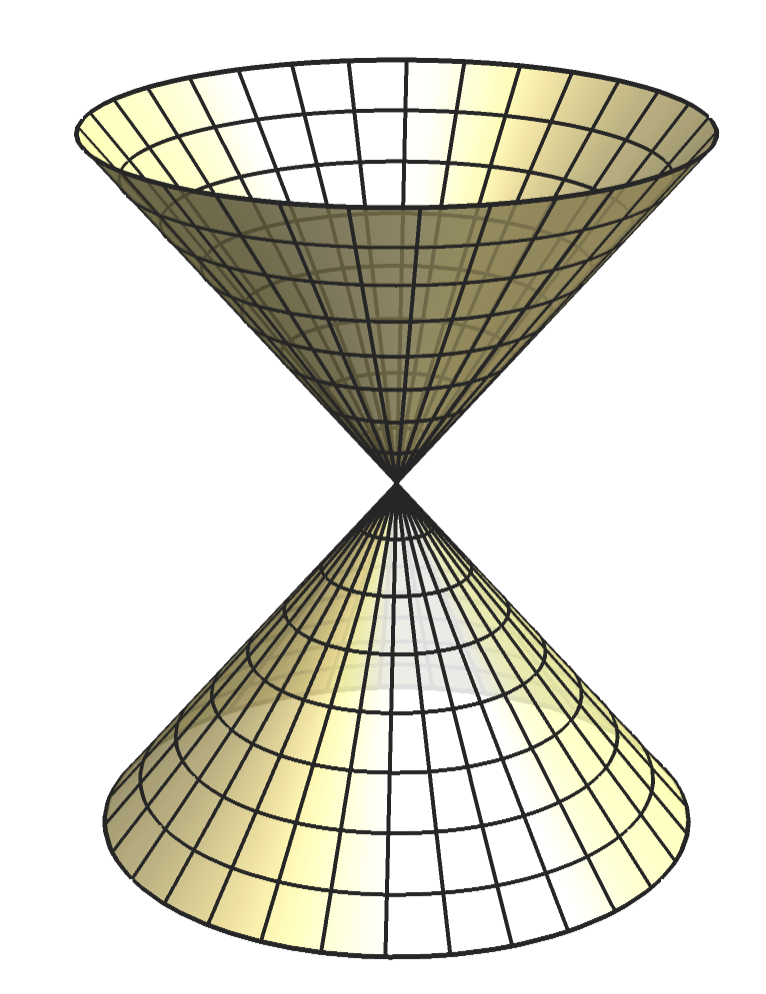}
        \par\vspace{0.2cm}
        (b) Cone \\ ($\theta' \neq 0$)
    \end{minipage}%
    \hfill
    \begin{minipage}[b]{0.31\linewidth}
        \centering
        \includegraphics[height=4cm]{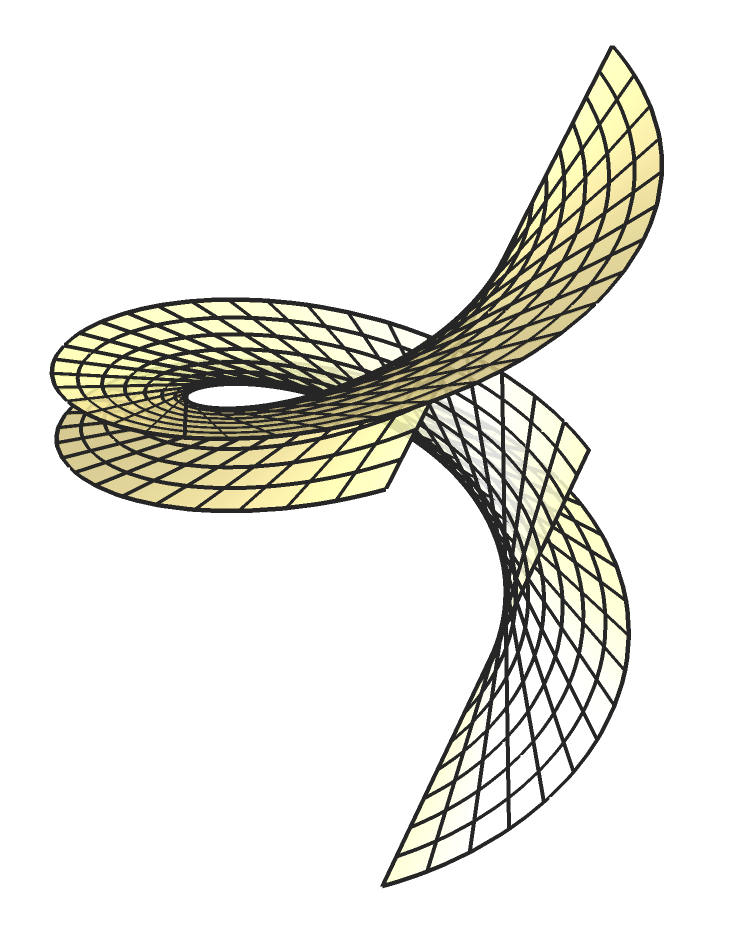}
        \par\vspace{0.2cm}
        (c) Tangent surface \\ ($\theta' \neq 0$)
    \end{minipage}
    \caption{Developable ruled surfaces ($K=0$) in isotropic three-space.}
    \label{fig:developable_surfaces}
\end{figure}

\begin{proof}
First, assume that $\theta'(u) = 0$. Since $W \neq 0$ by the non-degeneracy condition of the surface, equation \eqref{eq:dev_main} implies $\beta_3' = 0$. Consequently, the ruling vector field $\beta(u) = (\cos\theta, \sin\theta, \beta_3)$ becomes a constant vector, which represents a general cylindrical surface where the direction of the ruling does not change (see Figure \ref{fig:developable_surfaces}(a)).

Next, consider the case where $\theta'(u) \neq 0$. From equation \eqref{eq:dev_main}, we obtain $\alpha_3' = -\frac{W}{\theta'}\beta_3'$. Furthermore, by solving the orthogonal condition $F = \alpha_1'\cos\theta + \alpha_2'\sin\theta = 0$ and $W = \alpha_1'\sin\theta - \alpha_2'\cos\theta$ simultaneously, we find that the horizontal components satisfy $\alpha_1' = W\sin\theta = -\frac{W}{\theta'}\beta_1'$ and $\alpha_2' = -W\cos\theta = -\frac{W}{\theta'}\beta_2'$. That is, the tangent vector of the base curve is proportional to the derivative of the ruling vector as follows:
\begin{equation}
\alpha'(u) = -\frac{W(u)}{\theta'(u)}\beta'(u). \label{eq:dev_vector}
\end{equation}
To clearly identify the shape of the surface, let us define a new base curve $\gamma(u) = \alpha(u) + \frac{W(u)}{\theta'(u)}\beta(u)$. Taking the derivative of this curve and using equation \eqref{eq:dev_vector}, we get:
\begin{equation}
\gamma'(u) = \alpha'(u) + \left(\frac{W}{\theta'}\right)'\beta(u) + \frac{W}{\theta'}\beta'(u) = \left(\frac{W}{\theta'}\right)'\beta(u).
\end{equation}
This implies that $\gamma'(u)$ is parallel to the ruling $\beta(u)$.
If $\left(\frac{W}{\theta'}\right)' = 0$, then $\gamma(u) = p$ (a constant vector), and the surface becomes a cone parametrized by $X(u, \tilde{v}) = p + \tilde{v}\beta(u)$ (see Figure \ref{fig:developable_surfaces}(b)). On the other hand, if $\left(\frac{W}{\theta'}\right)' \neq 0$, $\beta(u)$ is in the tangent direction of $\gamma(u)$, so the surface becomes the tangent surface $X(u, \tilde{v}) = \gamma(u) + \tilde{v}\gamma'(u)$ (see Figure \ref{fig:developable_surfaces}(c)).
\end{proof}

\begin{remark}
The classification of developable surfaces ($K=0$) in isotropic space shares a topological similarity with that in Euclidean space. In $\mathbb{E}^3$, developable surfaces (excluding planes) are strictly classified into cylinders, cones, and tangent surfaces. Despite the degeneracy of the metric in isotropic space, the geometric framework for maintaining zero Gaussian curvature preserves the same topological types in both geometries, illustrating the intrinsic nature of ruled surfaces.
\end{remark}

\subsection{Constant Gaussian Curvature Surfaces ($K=c \neq 0$)}
\label{subsec:cgc}

We analyze the case where the Gaussian curvature is a non-zero constant $c$. The condition $K = c$ can be rewritten as the following identity by eliminating the denominator:
\begin{equation}
-(\alpha_3'\theta' + \beta_3'W)^2 = c(\theta'v - W)^4. \label{eq:cgc_main}
\end{equation}
This identity can also be resolved through a degree analysis with respect to $v$. Expanding the right-hand side of equation \eqref{eq:cgc_main} yields a polynomial of degree 4, $c(\theta')^4 v^4 - 4c(\theta')^3 W v^3 + \dots + c W^4$. On the other hand, the left-hand side is a function of $u$ only, independent of $v$. For this identity to hold for all $v$, the coefficient of $v^4$ must vanish.
That is, $c(\theta')^4 = 0$, and since $c \neq 0$, the angular velocity of the ruling must necessarily be $\theta'(u) = 0$.

\begin{theorem} \label{thm:cgc}
Let $M$ be a non-isotropic ruled surface in $\mathbb{I}^3$. $M$ has a non-zero constant Gaussian curvature $K=c$ under the following conditions:
\begin{enumerate}
    \item Case $c > 0$: No such surface exists.
    \item Case $c < 0$: The surface uniquely exists as a generalized conoid, i.e., in the form $l(x,y) = \pm\sqrt{-c}xy + C_1 y + f(x)$.
\end{enumerate}
\end{theorem}

\begin{figure}[htbp]
    \centering
    \includegraphics[height=4.5cm]{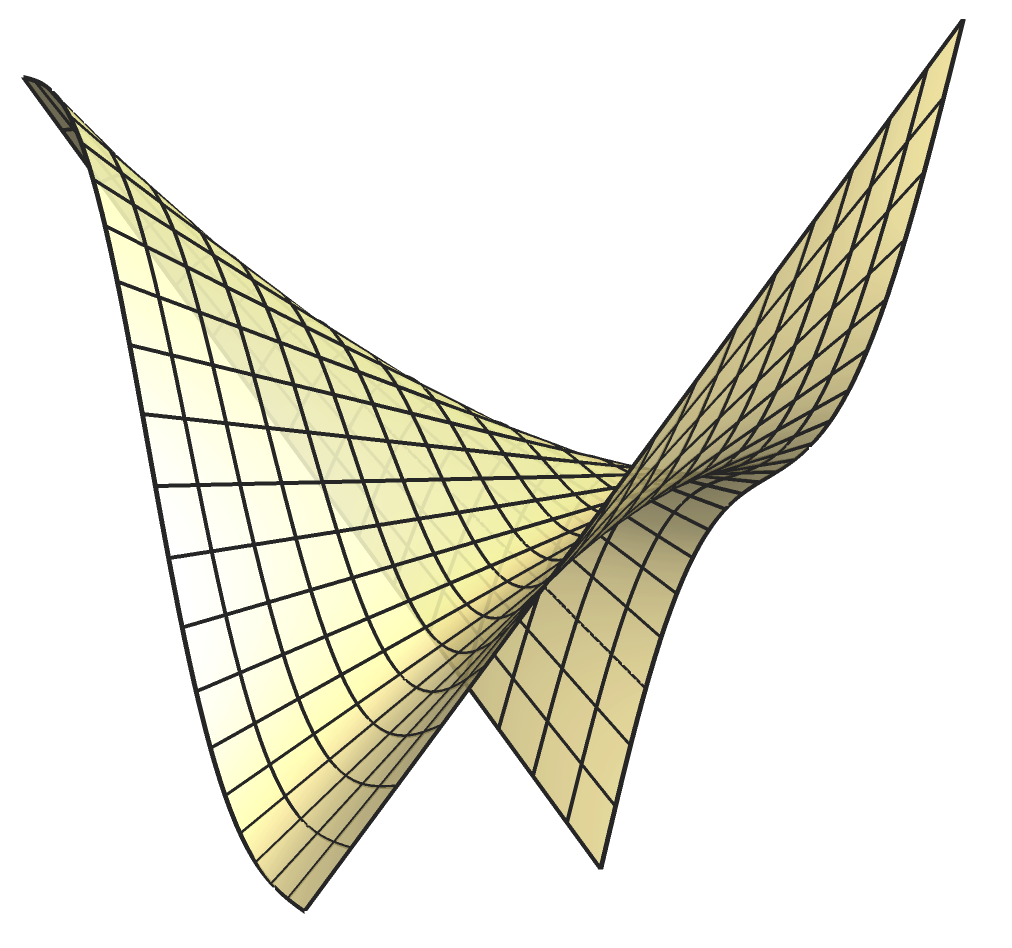}
    \caption{Generalized conoid ($K=c<0$).}
    \label{fig:conoid_surface}
\end{figure}

\begin{proof}
Substituting $\theta' = 0$ into equation \eqref{eq:cgc_main}, the left and right sides reduce to $-(\beta_3' W)^2 = c W^4$. Dividing both sides by $W^2$ (since $W \neq 0$), we obtain:
\begin{equation}
-(\beta_3')^2 = c W^2. \label{eq:cgc_reduced}
\end{equation}
Since $(\beta_3')^2 \ge 0$ and $W^2 > 0$, equation \eqref{eq:cgc_reduced} has real solutions if and only if $c \le 0$. Thus, no ruled surface satisfies the condition for $c > 0$.
For $c < 0$, solving the equation yields $\beta_3' = \pm\sqrt{-c}W$. Since $\theta' = 0$, we may set $\theta = \frac{\pi}{2}$, which gives $W = \alpha_1'$. Integrating this equation yields $\beta_3(u) = \pm\sqrt{-c}\alpha_1(u) + C_1$, where $C_1$ is a constant of integration.
Substituting these into the surface equation $l = \alpha_3(u) + v\beta_3(u)$ and applying the coordinate transformation $x = \alpha_1(u), y = v$, the surface is determined in the following explicit form:
\begin{equation}
l(x,y) = \pm\sqrt{-c}xy + C_1 y + f(x).
\end{equation}
(where $f(x) = \alpha_3(u)$). This represents a generalized conoid surface in $\mathbb{I}^3$ (see Figure \ref{fig:conoid_surface}).
\end{proof}

\begin{remark}
Theorem \ref{thm:cgc} explains why ruled surfaces with non-zero constant Gaussian curvature exist in isotropic space $\mathbb{I}^3$. First, since a ruled surface contains straight lines (rulings), the normal curvature along that direction is zero, implying that it cannot possess positive Gaussian curvature ($K \le 0$). Second, in Euclidean space $\mathbb{E}^3$, the area element diverges as one moves infinitely along the ruling, forcing the Gaussian curvature to asymptotically approach zero; hence, maintaining a non-zero constant curvature ($c \neq 0$) is impossible. However, under the degenerate metric of $\mathbb{I}^3$, distance measurement along the isotropic direction ($l$-axis) is excluded. Consequently, when the angular velocity of the ruling vanishes ($\theta'=0$), this geometric area expansion is neutralized. As a result, the curvature does not decay to zero but instead maintains a negative constant value ($c<0$), giving rise to the generalized conoid.
\end{remark}

\section{General Linear Weingarten Ruled Surfaces}
\label{Sec:5}

In this section, we integrate the properties of the mean curvature $H$ and the Gaussian curvature $K$ discussed individually in Sections \ref{Sec:3} and \ref{Sec:4}, to classify ruled surfaces satisfying the general linear Weingarten condition.

The linear Weingarten condition is defined for two real non-zero constants $a, b$ and a constant $c \in \mathbb{R}$ as follows:
\begin{equation}
aK + bH = c. \label{eq:weingarten_def}
\end{equation}
As established in Section \ref{Sec:2}, under the orthogonal parametrization ($F=0, G=1$), the curvatures are expressed as $K = \frac{-M(u)^2}{(\theta'v - W)^4}$ and $H = \frac{S(v)}{2(W - \theta'v)^3}$, where $M(u) := \alpha_3'\theta' + \beta_3'W = \det(\alpha',\beta,\beta')$ is the quantity introduced in Section \ref{Sec:4} (rescaled from the coefficient $m$ of Lemma 2.3 by the removed factor of $W-\theta'v$). Here, $S(v)$ is a polynomial corresponding to the numerator of the coefficient $l$ of the second fundamental form, specifically given by:
\begin{multline}
S(v) = -\det(\beta, \beta', \beta'')v^2 + \left[ \det(\alpha', \beta, \beta'') - \det(\alpha'', \beta, \beta') \right] v \\
+ \det(\alpha', \beta, \alpha'').
\end{multline}
Substituting these equations into equation \eqref{eq:weingarten_def} and multiplying both sides by the common denominator $2(\theta'v - W)^4$, we rearrange the terms into a polynomial with respect to the parameter $v$ to obtain the following master polynomial identity:
\begin{equation}
-2a\,M(u)^2 + b S(v)(W - \theta'v) = 2c(\theta'v - W)^4. \label{eq:weingarten_poly}
\end{equation}
This identity must hold for all $v \in \mathbb{R}$. While the left-hand side is structurally a polynomial of degree at most 3, the right-hand side is a polynomial of degree 4 when $\theta' \neq 0$ and $c \neq 0$.
Therefore, by the degree analysis, the coefficient of the highest degree term $v^4$ on the right-hand side, $2c(\theta')^4$, must be zero whenever $\theta' \neq 0$. This algebraic constraint forces $c=0$ in that case, and allows us to classify the surfaces into two cases according to whether the ruling twists or translates parallelly.

\begin{theorem} \label{thm:weingarten_general}
A non-isotropic ruled surface $M$ in $\mathbb{I}^3$ satisfies the general linear Weingarten condition $aK + bH = c$ ($a, b \neq 0$) if and only if it is congruent to one of the following:
\begin{enumerate}
    \item Case $\theta'(u) \neq 0$ (which forces $c=0$): $M$ is (a subset of) a non-isotropic plane $l = Ax + By + C_3$ for some constants $A, B, C_3 \in \mathbb{R}$.
    \item Case $\theta'(u) = 0$ (for every $c \in \mathbb{R}$): The direction of the ruling is constant, and $M$ is given as a linear combination of an isotropic hyperbolic paraboloid and an isotropic parabolic cylinder. The explicit equation is as follows:
    \begin{equation}
    l(x,y) = C_1 xy + \left( \frac{aC_1^2 + c}{b} \right)x^2 + C_2 x + d_1 y + C_3. \label{eq:weingarten_surface_eq}
    \end{equation}
    In particular, when $c=0$ and $C_1 \neq 0$, equation \eqref{eq:weingarten_surface_eq} yields a non-planar surface satisfying the homogeneous condition $aK+bH=0$; this surface is distinct from the non-isotropic plane obtained in Case 1.
\end{enumerate}
\end{theorem}

\begin{figure}[htbp]
    \centering
    \includegraphics[height=4.5cm]{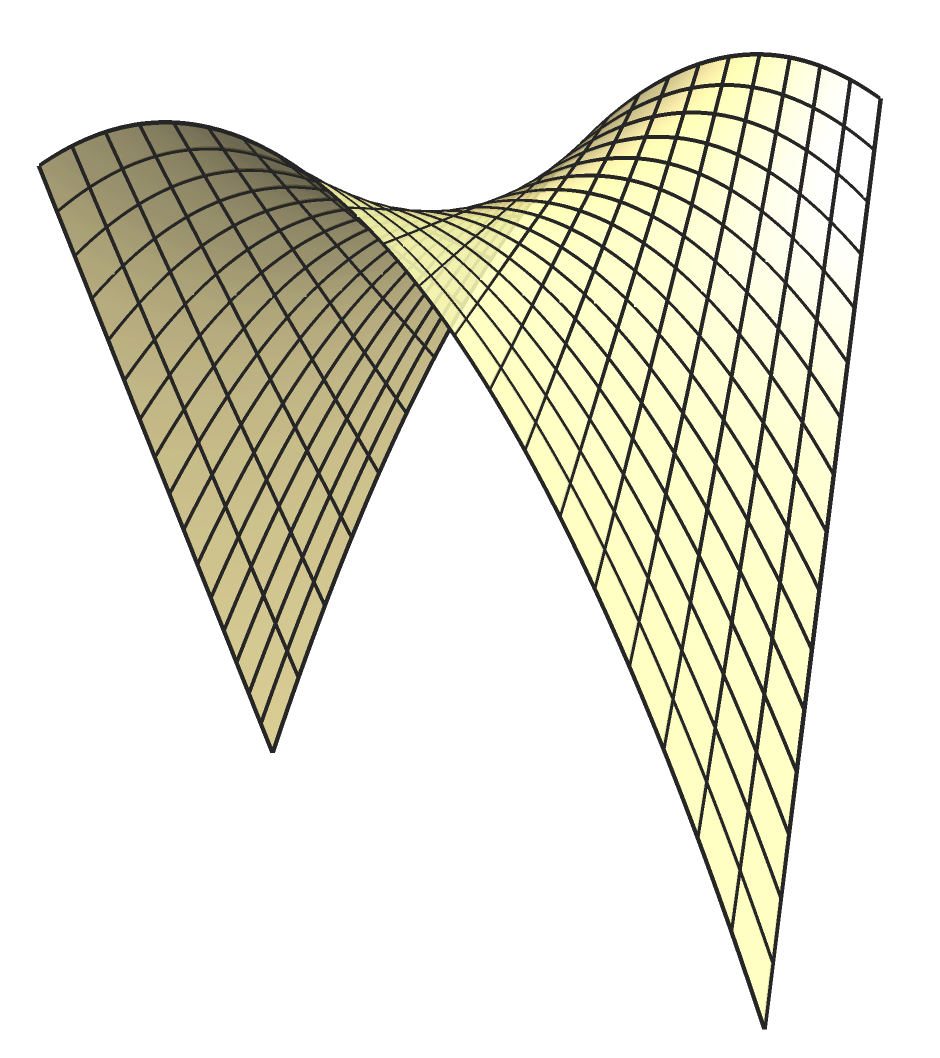}
    \caption{Linear Weingarten ruled surface ($\theta'=0$).}
    \label{fig:weingarten_surface}
\end{figure}

\begin{proof}
First, consider the case where $\theta'(u) \neq 0$. By the degree analysis above, this forces $c=0$, and equation \eqref{eq:weingarten_poly} reduces to
\begin{equation}
-2a\,M(u)^2 + b S(v)(W - \theta'v) = 0. \label{eq:case1_reduced}
\end{equation}
Recall from Section \ref{Sec:2} that $S(v)$ has leading coefficient $-\det(\beta,\beta',\beta'')$, so that
\begin{equation*}
S(v) = -\det(\beta,\beta',\beta'')v^2 + \left[\det(\alpha',\beta,\beta'')-\det(\alpha'',\beta,\beta')\right]v + \det(\alpha',\beta,\alpha'').
\end{equation*}
Comparing the coefficient of the highest degree term $v^3$ in \eqref{eq:case1_reduced}, which arises solely from the term $bS(v)\theta'v$, and using $b \neq 0,\ \theta' \neq 0$, we obtain
\begin{equation}
\det(\beta,\beta',\beta'') = 0. \label{eq:case1_i}
\end{equation}
Substituting \eqref{eq:case1_i} into $S(v)$, it degenerates to $S(v) = s_1 v + s_0$, where $s_1 := \det(\alpha',\beta,\beta'')-\det(\alpha'',\beta,\beta')$ and $s_0 := \det(\alpha',\beta,\alpha'')$, so that \eqref{eq:case1_reduced} becomes
\begin{equation}
-b s_1 \theta' v^2 + b(s_1 W - s_0\theta')v + b s_0 W - 2a\,M(u)^2 = 0. \label{eq:case1_expanded}
\end{equation}
Since \eqref{eq:case1_expanded} must hold for all $v$, comparing the coefficient of $v^2$ (using $b\neq0,\ \theta'\neq0$) forces $s_1=0$; substituting this back and comparing the coefficient of $v^1$ then forces $s_0=0$; and the remaining constant term forces $M(u)^2=0$ (using $a \neq 0$), i.e.
\begin{equation}
M(u) = \alpha_3'\theta' + \beta_3'W = 0. \label{eq:case1_M}
\end{equation}

We now solve \eqref{eq:case1_i} and \eqref{eq:case1_M} explicitly. By \eqref{eq:case1_M} together with the orthogonality relations $\alpha_1' = W\sin\theta,\ \alpha_2' = -W\cos\theta$ established in the proof of Theorem \ref{thm:developable}, we have $\alpha_3' = -\frac{W}{\theta'}\beta_3'$. Writing $\beta_3$ as a function of $\theta$ via the chain rule, equation \eqref{eq:case1_i} becomes the second-order linear ODE $\theta'\beta_3'' - \theta''\beta_3' + (\theta')^3\beta_3 = 0$, whose general solution is
\begin{equation}
\beta_3(u) = A\cos\theta(u) + B\sin\theta(u), \qquad A, B \in \mathbb{R}.
\end{equation}
Differentiating gives $\beta_3' = \theta'(-A\sin\theta + B\cos\theta)$, and substituting into $\alpha_3' = -\frac{W}{\theta'}\beta_3'$ yields
\begin{equation}
\alpha_3' = W(A\sin\theta - B\cos\theta) = A\,\alpha_1' + B\,\alpha_2'.
\end{equation}
Integrating, $\alpha_3(u) = A\alpha_1(u) + B\alpha_2(u) + C_3$ for a constant $C_3$. Since $x = \alpha_1 + v\beta_1 = \alpha_1 + v\cos\theta$ and $y = \alpha_2 + v\beta_2 = \alpha_2 + v\sin\theta$, we obtain, for every $u, v$,
\begin{equation}
l = \alpha_3 + v\beta_3 = A(\alpha_1 + v\cos\theta) + B(\alpha_2 + v\sin\theta) + C_3 = Ax + By + C_3.
\end{equation}
Hence $M$ is identically the non-isotropic plane $l = Ax + By + C_3$ for arbitrary constants $A, B, C_3 \in \mathbb{R}$; the case $A=B=0$ recovers the trivial horizontal plane $\beta_3 \equiv 0,\ \alpha_3 \equiv \text{const}$ as a special instance. Thus every non-degenerate ruled surface with $\theta'(u)\neq0$ satisfying $aK+bH=c$ (forcing $c=0$) is a non-isotropic plane. (The plane is omitted from the figures in this paper due to its visual triviality.)

Next, consider the case where $\theta'(u) = 0$. Substituting $\theta'=0$ into equation \eqref{eq:weingarten_poly}, the equation degenerates into a linear polynomial in $v$ as follows:
\begin{multline}
-2a(\beta_3' W)^2 + bW \left[ (\beta_3''W - \beta_3'W')v + (\alpha_3''W - \alpha_3'W') \right] \\
= 2cW^4.
\end{multline}
Note that this derivation makes no use of the value of $c$; it holds identically for every $c \in \mathbb{R}$, including $c=0$. For this identity to hold for all $v$, the coefficient of $v$ must be zero, which yields the identical quotient rule structure $\beta_3''W - \beta_3'W' = 0$ as seen in Sections \ref{Sec:3} and \ref{Sec:4}. Integrating gives $\beta_3' = C_1 W$ ($C_1$ is a constant).
Substituting this into the constant term of the equation and rearranging, we obtain the following differential equation for the base curve:
\begin{equation}
b(\alpha_3''W - \alpha_3'W') = 2(aC_1^2 + c)W^3, \label{eq:weingarten_diff}
\end{equation}
which again holds for every $c \in \mathbb{R}$. Since $\theta' = 0$, we can set $\theta = \frac{\pi}{2}$ via a rotation transformation, yielding $W = \alpha_1'(u)$ from the $F=0$ condition. Dividing both sides of equation \eqref{eq:weingarten_diff} by $b W^3$ and integrating the equation provides the following relation for the isotropic height component $\alpha_3$:
\begin{equation}
\alpha_3(u) = \left( \frac{aC_1^2 + c}{b} \right)(x(u))^2 + C_2 x(u) + C_3.
\end{equation}
Furthermore, from $\beta_3' = C_1 x'(u)$, we have $\beta_3(u) = C_1 x(u) + d_1$. Substituting these into the surface parametrization $l(x,y) = \alpha_3(u) + v\beta_3(u)$ and replacing $y=v$, the explicit algebraic equation of the surface is derived for every $c \in \mathbb{R}$:
\begin{equation}
l(x,y) = C_1 xy + \left( \frac{aC_1^2 + c}{b} \right)x^2 + C_2 x + d_1 y + C_3.
\end{equation}
The first term ($C_1 xy$) of this equation forms an isotropic hyperbolic paraboloid, and the second term ($x^2$) forms an isotropic parabolic cylinder, regardless of whether $c$ vanishes. In particular, when $c=0$ and $C_1 \neq 0$, the coefficient of the $x^2$ term reduces to $\frac{aC_1^2}{b} \neq 0$, so the surface remains a genuine (non-planar) linear combination of the two basic quadric surfaces rather than degenerating to a plane; this case is distinct from Case 1. Thus, a general linear Weingarten ruled surface with $\theta'=0$ is determined, for every $c \in \mathbb{R}$, by the linear combination of these two basic quadric surfaces (see Figure \ref{fig:weingarten_surface}).
\end{proof}

\begin{remark}[Linear combination parameters] \label{rem:dial_analysis}
In the equation of Theorem \ref{thm:weingarten_general},
\begin{equation}
l(x,y) = C_1 xy + \left( \frac{aC_1^2 + c}{b} \right)x^2 + C_2 x + d_1 y + C_3,
\end{equation}
the coefficient $C_1$ of the $xy$ term, determined from the relation $\beta_3' = C_1 W$, forms the isotropic hyperbolic paraboloid component of the surface, and the $x^2$ term forms the isotropic parabolic cylinder component with coefficient
\begin{equation}
\mathcal{D}(a, b, c) = \frac{aC_1^2 + c}{b}. \label{eq:dial_coeff}
\end{equation}
Thus, for a given coefficient $C_1$, the coefficients $(a, b, c)$ of the Weingarten condition determine the linear combination weight of the parabolic cylinder component relative to the hyperbolic paraboloid component, for every $c \in \mathbb{R}$ including $c=0$. Throughout this variation, the angular velocity of the ruling remains zero ($\theta'=0$).
\end{remark}

\section*{Acknowledgements}
The author is deeply grateful to Professor Seong-Deog Yang (Korea University) for his insightful guidance and constructive feedback, which fundamentally shaped the core ideas of this research.

\section*{Statements and Declarations}
Funding: The author did not receive support from any organization for the submitted work.

Competing interests: The author has no competing interests to declare that are relevant to the content of this article.

Data availability: Data sharing is not applicable to this article as no datasets were generated or analysed during the current study.

\end{document}